\documentclass[12pt]{amsart}
\usepackage[letterpaper,margin=1in,headsep=14pt]{geometry}
\usepackage{amsmath,amssymb,amsthm,latexsym}
\usepackage{mathptmx}
\usepackage{upgreek}
\usepackage{array}
\usepackage[svgnames]{xcolor}
\usepackage[alphabetic]{amsrefs}
\usepackage[colorlinks,linkcolor=DarkBlue,citecolor=DarkGreen,urlcolor=DarkBlue]{hyperref}

\allowdisplaybreaks
\numberwithin{equation}{section}
\newtheorem{thm}{Theorem}[section]
\newtheorem{prop}[thm]{Proposition}
\newtheorem{lem}[thm]{Lemma}
\newtheorem{coro}[thm]{Corollary}
\newtheoremstyle{remarks}{}{}{\normalfont}{}{\scshape}{.}{ }{}
\theoremstyle{remarks}
\newtheorem{remark}[thm]{Remark}
\newenvironment{rem}{\begin{remark}}{\hfill$\Diamond$\end{remark}}
\newtheorem{example}[thm]{Example}
\newenvironment{exam}{\begin{example}}{\hfill$\Diamond$\end{example}}

\newcommand{\K}{\mathbb{K}}
\newcommand{\C}{\mathbb{C}}
\newcommand{\om}{\upomega}
\newcommand{\la}{\uplambda}
\newcommand{\A}{\widetilde{A}}
\newcommand{\B}{\widetilde{B}}
\newcommand{\Ca}{\widetilde{C}}
\newcommand{\ang}[2]{\langle #1,#2\rangle}
\DeclareMathOperator{\ad}{ad}
\DeclareMathOperator{\tr}{tr}

\begin{document}

\title{Simple $\om$-Lie algebras and $4$-dimensional $\om$-Lie algebras over $\C$}

\author{Yin Chen}
\address{School of Mathematics and Physics, Key Laboratory of ECOFM of Jiangxi Education Institute, Jinggangshan University, Ji'an 343009, Jiangxi, China \& Department of Finance and Management Science, University of Saskatchewan, Saskatoon, SK, Canada, S7N 5A7}
\email{yin.chen@usask.ca}

\author{Runxuan Zhang}
\address{Department of Mathematics and Information Technology, Concordia University of Edmonton, Edmonton, AB, Canada, T5B 4E4}
\email{runxuan.zhang@concordia.ab.ca}

\date{December 24, 2026}


\begin{abstract}
We study finite-dimensional complex $\om$-Lie algebras that are not Lie algebras. We prove that every simple algebra of this kind has dimension three, and we describe these simple algebras up to isomorphism. We also classify the four-dimensional algebras of this kind up to isomorphism. The classification consists of eight algebras and two one-parameter families, and we determine when two members of a family are isomorphic. Our proofs use a formula that expresses the bilinear form through the traces of adjoint maps, and the action of the kernel of the bilinear form on a quotient space of dimension two.
\end{abstract}

\maketitle
\baselineskip=16pt

\section{Introduction}

\noindent Let $\K$ be a field of characteristic zero. Nurowski \cite{Nur07} introduced a generalization of Lie algebras in which the Jacobi identity is modified by a bilinear form, serving for establishing connections with isoparametric hypersurfaces in Riemannian geometry in \cites{BN07,Nur08}. An \emph{$\om$-Lie algebra} over $\K$ is a finite-dimensional vector space $L$ over $\K$ together with a skew-symmetric bilinear bracket $[-,-]:L\times L\longrightarrow L$ and a bilinear form $\om:L\times L\longrightarrow\K$ such that
\begin{equation}\label{jacobi}
[[u,v],w]+[[v,w],u]+[[w,u],v]=\om(u,v)w+\om(v,w)u+\om(w,u)v
\end{equation}
for all $u,v,w\in L$. The identity (\ref{jacobi}) is called the \emph{$\om$-Jacobi identity}. Every Lie algebra is an $\om$-Lie algebra with $\om=0$, and we say that an $\om$-Lie algebra is \emph{non-Lie} if the bracket does not satisfy the Jacobi identity.

Classifications in low dimensions supply explicit examples and test cases for the structure theory of nonassociative algebras; see for example, \cites{PZ90,BM01,Bai09,ZB12}. Every $\om$-Lie algebra of dimension at most two is a Lie algebra. In dimension three, Nurowski \cite{Nur07} described the real $\om$-Lie algebras, and \cite{CLZ14} classified the non-Lie $\om$-Lie algebras over the complex field and over the real field. The next steps are to classifying dimension four and to determine all finite-dimensional simple $\om$-Lie algebras. Both results were obtained in \cite{CZ17}. Later work used the list of four-dimensional algebras in the computation of derivations and automorphisms \cite{CZZZ18} and in the description of all finite-dimensional complex $\om$-Lie algebras \cite{CNY23}.

The method in \cite{CZ17} starts with a three-dimensional subalgebra $W$ of a four-dimensional $\om$-Lie algebra and determines all extensions of $W$ by one vector. However, this method was carried out only for non-Lie subalgebras $W$, and the resulting list contains isomorphic algebras. The present article is a revised version of \cite{CZ17} with a different proof, which does not use three-dimensional subalgebras. Our primary objective here  is to determine the finite-dimensional simple non-Lie $\om$-Lie algebras over $\C$ and to classify the four-dimensional non-Lie $\om$-Lie algebras over $\C$ up to isomorphism.

To articulate our main results, we first recall the classification in dimension three. By \cite{CLZ14}*{Theorem 1.1}, every non-Lie $\om$-Lie algebra of dimension three over $\C$ is isomorphic to one of the algebras in Table \ref{tab1}, and the only isomorphisms between different algebras in Table \ref{tab1} are $C_{\upalpha}\cong C_{\upalpha^{-1}}$. Here $\{x,y,z\}$ is a basis, and the values of $\om$ on the pairs of basis vectors that do not appear in the table are zero.

\begin{table}[ht]
\caption{Non-Lie $\om$-Lie algebras of dimension 3 over $\C$.}\label{tab1}
\renewcommand{\arraystretch}{1.2}
\begin{tabular}{l|c|c|c|l|l}
\hline
Algebra & $[x,y]$ & $[x,z]$ & $[y,z]$ & Bilinear form & Parameter\\
\hline
$L_1$ & $y$ & $0$ & $z$ & $\om(x,y)=1$ & \\
$L_2$ & $0$ & $y$ & $z$ & $\om(x,z)=1$ & \\
$A_0$ & $x$ & $x+y$ & $z$ & $\om(y,z)=-1$ & \\
$B$ & $y$ & $y+z$ & $x$ & $\om(y,z)=2$ & \\
$C_{\upalpha}$ & $y$ & $\upalpha z$ & $x$ & $\om(y,z)=1+\upalpha$ & $\upalpha\in\C\setminus\{0,-1\}$\\
\hline
\end{tabular}
\end{table}

An $\om$-Lie algebra $L$ is \emph{simple} if $[L,L]\neq0$ and $L$ has no ideals except $0$ and $L$. The first main result determines all simple non-Lie $\om$-Lie algebras of finite dimension.

\begin{thm}\label{thm1}
Every finite-dimensional simple non-Lie $\om$-Lie algebra over $\C$ is isomorphic to one of the algebras $A_0$, $B$ and $C_{\upalpha}$ with $\upalpha\in\C\setminus\{0,-1\}$, and all these algebras are simple.
\end{thm}

In particular, there are no simple non-Lie $\om$-Lie algebras of finite dimension $> 3$, in contrast to the theory of Lie algebras. The key idea of the proof is to consider the linear function 
$$\la(u):=\tr(\ad_u)/(n-2)$$ on an $\om$-Lie algebra $L$ of dimension $n\geq3$. The $\om$-Jacobi identity implies that $\om(u,v)=\la([u,v])$ for all $u,v\in L$, and that the kernel $R$ of $\om$ has codimension two if $L$ is non-Lie. Hence, the kernel $R$ acts on the two-dimensional space $L/R$ by $2\times2$ matrices. The analysis of these matrices gives an explicit ideal of $L$ for every $n\geq4$; see Proposition \ref{prop3.3}.

The same action leads to a classification in dimension four. Table \ref{tab2} contains algebras with a basis $\{x,y,z,e\}$, where the subspace spanned by $x,y,z$ is a subalgebra isomorphic to an algebra in Table \ref{tab1} with the same relations. The form $\om$ extends the form of this subalgebra by $\om(e,x)=\om(e,y)=\om(e,z)=0$, except that $\om(e,x)=1$ for $L_{1,8}$.

\begin{table}[ht]
\caption{Non-Lie $\om$-Lie algebras of dimension 4 over $\C$.}\label{tab2}
\renewcommand{\arraystretch}{1.2}
\begin{tabular}{l|c|c|c|c|l}
\hline
Algebra & Subalgebra & $[e,x]$ & $[e,y]$ & $[e,z]$ & Parameter\\
\hline
$E_{1,\upalpha}$ & $L_1$ & $\upalpha e$ & $-e$ & $0$ & $\upalpha\in\C$\\
$L_{1,2}$ & $L_1$ & $z$ & $-e$ & $0$ & \\
$L_{1,7}$ & $L_1$ & $e$ & $-e+z$ & $0$ & \\
$L_{1,8}$ & $L_1$ & $e+y$ & $-e+z$ & $0$ & \\
$L_{2,1}$ & $L_2$ & $0$ & $-e$ & $0$ & \\
$L_{2,2}$ & $L_2$ & $z$ & $-e$ & $0$ & \\
$L_{2,3}$ & $L_2$ & $e$ & $-e$ & $0$ & \\
$\A_0$ & $A_0$ & $0$ & $0$ & $e$ & \\
$\B$ & $B$ & $-2e$ & $0$ & $0$ & \\
$\Ca_{\upalpha}$ & $C_{\upalpha}$ & $-(1+\upalpha)e$ & $0$ & $0$ & $\upalpha\in\C\setminus\{0,-1\}$\\
\hline
\end{tabular}
\end{table}

\begin{thm}\label{thm2}
Every non-Lie $\om$-Lie algebra of dimension $4$ over $\C$ is isomorphic to one of the algebras in Table \ref{tab2}, and the only isomorphisms between different algebras in Table \ref{tab2} are $E_{1,\upalpha}\cong E_{1,-\upalpha}$ and $\Ca_{\upalpha}\cong\Ca_{\upalpha^{-1}}$.
\end{thm}

The proof distinguishes two cases, according to whether $\la$ vanishes on $R$. If $\la(R)=0$, then $L$ is determined by the restrictions of two adjoint maps to $R$, or $L$ is isomorphic to $\A_0$. If $\la(R)\neq0$, then $L$ is isomorphic to $L_{2,2}$, or $L$ has a one-dimensional ideal with a quotient isomorphic to $L_2$, $B$ or $C_{\upalpha}$. Theorem \ref{thm2} shows that every non-Lie $\om$-Lie algebra of dimension $4$ over $\C$ contains a non-Lie subalgebra of dimension three (Corollary \ref{cor4.4}). This statement was used in \cite{CZ17} implicitly. In Section \ref{sec5}, Table \ref{tab3} translates the list in \cite{CZ17} into the list in Table \ref{tab2}.

\vspace{3mm}
\noindent\textbf{Layout and conventions.} Section \ref{sec2} proves the trace formula for $\om$ and describes the kernel of $\om$ together with the action of this kernel. Section \ref{sec3} is devoted to the proof of Theorem \ref{thm1}, and Section \ref{sec4} contains the proof of Theorem \ref{thm2}. Section \ref{sec5} compares Theorem \ref{thm2} with the list in \cite{CZ17} and discusses two constructions related to $\om$-Lie algebras. Throughout, $\K$ denotes a field of characteristic zero. For an $\om$-Lie algebra $L$ and $u\in L$, the adjoint map $\ad_u:L\longrightarrow L$ sends $v$ to $[u,v]$, and $[L,L]$ denotes the subspace spanned by all brackets. The letters $x,y,z,e$ are reserved for the basis vectors in Tables \ref{tab1} and \ref{tab2}. We refer to the statements in the revised version of \cite{CLZ14}, where the algebra $B$ is denoted by $B_1$.

\section{Kernel of the Bilinear Form}\label{sec2}

\noindent In this section, $L$ denotes an $\om$-Lie algebra of finite dimension $n\geq3$ over $\K$. Section 2.1 expresses the form $\om$ through the traces of adjoint maps, Section 2.2 determines the kernel of $\om$ as an algebra, and Section 2.3 studies the action of this kernel on the quotient space.

\subsection{Trace formula} For $u,v,w\in L$, we write
\begin{equation}\label{J}
J(u,v,w):=[[u,v],w]+[[v,w],u]+[[w,u],v]
\end{equation}
for the left-hand side of (\ref{jacobi}). Setting $v=u$ in (\ref{jacobi}), we obtain $\om(u,u)w+(\om(u,w)+\om(w,u))u=0$ for all $u,w\in L$. If $u\neq0$, we choose $w\notin\K u$ and deduce that $\om(u,u)=0$. Hence, $\om$ is skew-symmetric. We define a linear function $\la$ on $L$ by
\begin{equation}\label{lambda}
\la(u):=\frac{1}{n-2}\,\tr(\ad_u).
\end{equation}

\begin{lem}\label{lem2.1}
For all $u,v\in L$, we have $\om(u,v)=\la([u,v])$.
\end{lem}

\begin{proof}
Fix $u,v\in L$, and consider the linear map on $L$ that sends $w$ to $J(u,v,w)$. By (\ref{J}), this map is $\ad_{[u,v]}-\ad_u\ad_v+\ad_v\ad_u$. Since the trace of a commutator is zero, the trace of this map is $\tr(\ad_{[u,v]})$. On the other hand, the right-hand side of (\ref{jacobi}) shows that this map sends $w$ to $\om(u,v)w+\om(v,w)u+\om(w,u)v$. The three summands have the traces $n\,\om(u,v)$, $\om(v,u)$ and $\om(v,u)$, respectively. Since $\om$ is skew-symmetric, we deduce that $\tr(\ad_{[u,v]})=(n-2)\,\om(u,v)$.
\end{proof}

By Lemma \ref{lem2.1}, the form $\om$ is determined by the bracket. Hence, every isomorphism $f:L\longrightarrow M$ of algebras between $\om$-Lie algebras of dimension $n\geq3$ satisfies
\begin{equation}\label{iso}
\om_M(f(u),f(v))=\om_L(u,v)\quad\textrm{and}\quad \la_M(f(u))=\la_L(u)
\end{equation}
for all $u,v\in L$. The proof also shows that $L$ is a Lie algebra if and only if $\om=0$.

\subsection{Quadratic identity} For $u,v\in L$, we write $\ang{u}{v}:=[u,v]-\la(u)v+\la(v)u$. Then $\la(\ang{u}{v})=\la([u,v])$, and Lemma \ref{lem2.1} gives
\begin{equation}\label{ang}
\la(\ang{u}{v})=\om(u,v).
\end{equation}
The following identity connects the form $\om$ with the bracket and is the main tool of this article.

\begin{prop}\label{prop2.2}
For all $u,v,w,t\in L$, we have
\begin{equation}\label{quad}
\begin{split}
\om(u,v)\ang{w}{t}&-\om(u,w)\ang{v}{t}+\om(u,t)\ang{v}{w}\\
&+\om(v,w)\ang{u}{t}-\om(v,t)\ang{u}{w}+\om(w,t)\ang{u}{v}=0.
\end{split}
\end{equation}
\end{prop}

\begin{proof}
Every skew-symmetric bracket satisfies the identity
\begin{equation}\label{four}
\begin{split}
&[J(u,v,w),t]-[J(u,v,t),w]+[J(u,w,t),v]-[J(v,w,t),u]\\
&\quad=J([u,v],w,t)-J([u,w],v,t)+J([u,t],v,w)\\
&\qquad+J([v,w],u,t)-J([v,t],u,w)+J([w,t],u,v).
\end{split}
\end{equation}
Indeed, $J([u,v],w,t)=[[[u,v],w],t]-[[[u,v],t],w]+[[w,t],[u,v]]$, and the other five terms on the right-hand side of (\ref{four}) have the same form. The six summands of the type $[[w,t],[u,v]]$ cancel in pairs, and the remaining twelve summands are the summands on the left-hand side.

We substitute (\ref{jacobi}) into (\ref{four}). Let $S$ denote the sum
$$\om(u,v)[w,t]-\om(u,w)[v,t]+\om(u,t)[v,w]+\om(v,w)[u,t]-\om(v,t)[u,w]+\om(w,t)[u,v],$$
and let $g(u,v,w):=\om([u,v],w)+\om([v,w],u)+\om([w,u],v)$. The left-hand side of (\ref{four}) is $2S$, and the right-hand side is $S+g(u,v,w)t-g(u,v,t)w+g(u,w,t)v-g(v,w,t)u$. Hence,
\begin{equation}\label{S}
S=g(u,v,w)t-g(u,v,t)w+g(u,w,t)v-g(v,w,t)u.
\end{equation}
By Lemma \ref{lem2.1} and (\ref{jacobi}), we have
$$g(u,v,w)=\la(J(u,v,w))=\om(u,v)\la(w)+\om(v,w)\la(u)+\om(w,u)\la(v).$$
Thus, the terms on the right-hand side of (\ref{S}) that contain $\om(u,v)$ are $\om(u,v)(\la(w)t-\la(t)w)$, and the terms that contain the other five values of $\om$ have the same form. Moving these terms to the left-hand side of (\ref{S}), we obtain (\ref{quad}).
\end{proof}

We write $R:=\{u\in L\mid\om(u,v)=0\textrm{ for all }v\in L\}$ for the kernel of $\om$. The next proposition describes $R$ as a subspace and as an algebra.

\begin{prop}\label{prop2.3}
Let $L$ be a non-Lie $\om$-Lie algebra of finite dimension $n\geq3$ over $\K$. Then $\dim(R)=n-2$. Moreover, $[r,s]=\la(r)s-\la(s)r$ for all $r,s\in R$.
\end{prop}

\begin{proof}
Applying $\la$ to (\ref{quad}) and using (\ref{ang}), we see that
\begin{equation}\label{pfaff}
2\big(\om(u,v)\om(w,t)-\om(u,w)\om(v,t)+\om(u,t)\om(v,w)\big)=0
\end{equation}
for all $u,v,w,t\in L$. Since $L$ is non-Lie, we have $\om\neq0$, and we choose $u,v\in L$ with $\om(u,v)=1$. The subspace $U:=\{w\in L\mid\om(u,w)=\om(v,w)=0\}$ is a complement of the plane spanned by $u$ and $v$. For $w,t\in U$, the equation (\ref{pfaff}) gives $\om(w,t)=0$. Hence, $U=R$ and $\dim(R)=n-2$. For $w,t\in R$, the identity (\ref{quad}) with the chosen vectors $u$ and $v$ reduces to $\ang{w}{t}=0$, which is the second statement.
\end{proof}

\subsection{Action of the kernel} From now on, let $L$ be a non-Lie $\om$-Lie algebra of finite dimension $n\geq3$ over $\K$. For $r\in R$ and $u\in L$, Lemma \ref{lem2.1} gives
\begin{equation}\label{lr}
\la([r,u])=\om(r,u)=0.
\end{equation}
For $r,s\in R$ and $u,v\in L$, the $\om$-Jacobi identity reads
\begin{equation}\label{jr}
J(r,s,u)=0\quad\textrm{and}\quad J(r,u,v)=\om(u,v)r.
\end{equation}
By Proposition \ref{prop2.3}, the subspace $R$ is stable under $\ad_r$ for every $r\in R$. Hence, $\ad_r$ induces a linear map $T_r:L/R\longrightarrow L/R$ on a space of dimension two. We write $\overline{u}\in L/R$ for the class of $u\in L$.

\begin{lem}\label{lem2.4}
For all $r,s\in R$, we have $\tr(T_r)=\la(r)$ and $T_rT_s-T_sT_r=\la(r)T_s-\la(s)T_r$.
\end{lem}

\begin{proof}
The trace of $\ad_r$ is $(n-2)\la(r)$. By Proposition \ref{prop2.3}, the restriction of $\ad_r$ to $R$ sends $s$ to $\la(r)s-\la(s)r$, and the trace of this restriction is $(n-2)\la(r)-\la(r)$. Hence, $\tr(T_r)=\la(r)$. The first equation in (\ref{jr}) means that $\ad_{[r,s]}=\ad_r\ad_s-\ad_s\ad_r$, and Proposition \ref{prop2.3} gives $\ad_{[r,s]}=\la(r)\ad_s-\la(s)\ad_r$. Passing to $L/R$, we obtain the second equation.
\end{proof}

Let $R_0:=\{s\in R\mid\la(s)=0\}$. Then $R_0$ is an abelian subalgebra of dimension at least $n-3$. By Lemma \ref{lem2.4}, the maps $T_s$ with $s\in R_0$ have trace zero and commute with each other. A $2\times2$ matrix with trace zero that commutes with a nonzero matrix $M$ with trace zero is a multiple of $M$. Therefore, if $T_s\neq0$ for some $s\in R_0$, then there exist a nonzero linear map $M$ on $L/R$ with trace zero and a nonzero linear function $h$ on $R_0$ such that
\begin{equation}\label{hM}
T_s=h(s)M\quad\textrm{for all }s\in R_0.
\end{equation}

\section{Simple $\om$-Lie Algebras}\label{sec3}

\noindent This section proves Theorem \ref{thm1}. Lemmas \ref{lem3.1} and \ref{lem3.2} describe the non-Lie $\om$-Lie algebras for which the maps in (\ref{hM}) do not vanish, and Proposition \ref{prop3.3} gives an ideal in all cases with $n\geq4$. The two lemmas are also used in Section \ref{sec4}. We keep the notation of Section \ref{sec2}.

\subsection{Two lemmas} The first lemma treats the case where $\la$ does not vanish on $R$.

\begin{lem}\label{lem3.1}
Let $n\geq4$, let $r\in R$ with $\la(r)=1$, and suppose that $T_s\neq0$ for some $s\in R_0$. Then there exists a vector $v\in L\setminus R$ such that $T_r(\overline{v})=\overline{v}$, $T_s(\overline{v})=0$ for all $s\in R_0$, and $[L,L]\subseteq R\oplus\K v$.
\end{lem}

\begin{proof}
Let $M$ and $h$ be as in (\ref{hM}). Lemma \ref{lem2.4} gives $T_rM-MT_r=M$. Multiplying by $M$ and taking traces, we obtain $\tr(M^2)=0$. Since $M$ is a $2\times2$ matrix with trace zero, the Cayley--Hamilton theorem shows that $M^2=\frac{1}{2}\tr(M^2)I_2=0$. We choose $u\in L$ with $M(\overline{u})\neq0$ and $v\in L$ with $\overline{v}=M(\overline{u})$. Then $M(\overline{v})=0$, and $\{\overline{u},\overline{v}\}$ is a basis of $L/R$. Write $T_r(\overline{u})=a\overline{u}+b\overline{v}$ with $a,b\in\K$. Then
$$T_r(\overline{v})=T_rM(\overline{u})=MT_r(\overline{u})+M(\overline{u})=(a+1)\overline{v}.$$
Since $\tr(T_r)=\la(r)=1$, we have $2a+1=1$. Hence, $a=0$ and $T_r(\overline{v})=\overline{v}$.

Set $P:=R\oplus\K v$. Since $R=\K r\oplus R_0$, the images of $T_r$ and $T_s$ show that $[R,L]\subseteq P$. It remains to prove that $[u,v]\in P$. By (\ref{jr}), we have
$$[[r,u],v]+[[u,v],r]+[[v,r],u]=\om(u,v)r\in P.$$
Since $[r,u]\in P$ and $[P,v]\subseteq[R,v]\subseteq P$, the first term lies in $P$. The second term lies in $[L,R]\subseteq P$. Since $[v,r]\in-v+R$, the third term lies in $[u,v]+P$. Therefore, $[u,v]\in P$.
\end{proof}

The second lemma treats the case where $\la$ vanishes on $R$. In this case, $R=R_0$ is abelian by Proposition \ref{prop2.3}, and we set $K:=\{s\in R\mid T_s=0\}$.

\begin{lem}\label{lem3.2}
Let $n\geq4$, let $\la(R)=0$, and suppose that $T_s\neq0$ for some $s\in R$. Then there exist $u,v\in L$, $r\in R$ and a nonzero scalar $a\in\K$ such that $L=K\oplus\K r\oplus\K u\oplus\K v$,
$$[r,u]=v,\qquad [r,v]+ar\in K,\qquad [u,v]-au\in R\oplus\K v,$$
and such that $[s,v]=0$ and $[s,u]=-a^{-1}\om(u,v)s$ for all $s\in K$.
\end{lem}

\begin{proof}
Let $M$ and $h$ be as in (\ref{hM}). Then $K$ is the kernel of $h$, and $\dim(K)=n-3\geq1$. We choose $r\in R$ with $h(r)=1$.

\textsc{Step 1}. We show that $M^2=0$. Let $s\in K$ and $u\in L$. The first equation in (\ref{jr}) reads $[[r,s],u]+[[s,u],r]+[[u,r],s]=0$. Since $R$ is abelian and $[s,u]\in R$, the first two terms vanish. Hence,
\begin{equation}\label{central}
[[r,u],s]=0\quad\textrm{for all }s\in K\textrm{ and }u\in L.
\end{equation}
If $M$ is invertible, then $L=[r,L]+R$, and (\ref{central}) shows that $[L,s]=0$ for all $s\in K$. For $s\neq0$ and $u,v\in L$ with $\om(u,v)=1$, the second equation in (\ref{jr}) gives $s=J(s,u,v)=[[u,v],s]=0$, which is a contradiction. Hence, $M$ is not invertible. Since $\tr(M)=0$, we deduce that $M^2=0$.

\textsc{Step 2}. We choose $u\in L$ with $M(\overline{u})\neq0$ and set $v:=[r,u]$. Then $\overline{v}=M(\overline{u})$ and $M(\overline{v})=0$. Hence, $\{\overline{u},\overline{v}\}$ is a basis of $L/R$, and $c:=\om(u,v)\neq0$. By (\ref{central}), we have $[s,v]=0$ for all $s\in K$. Moreover, $[r,v]\in R$. Write $[u,v]=au+bv+t$ with $a,b\in\K$ and $t\in R$. The second equation in (\ref{jr}) for $r,u,v$ gives
\begin{equation}\label{ruv}
cr=[[r,u],v]+[[u,v],r]+[[v,r],u]=-av-b[r,v]-[[r,v],u].
\end{equation}
Since $[[r,v],u]\in h([r,v])v+R$, a comparison of the coefficients of $v$ shows that $h([r,v])=-a$, that is, $[r,v]+ar\in K$.

\textsc{Step 3}. Let $s\in K$. Since $T_s=0$, we have $[s,u]\in R$ and $[s,u]=h([s,u])r+k$ with $k\in K$. Since $[k,v]=[s,v]=0$, the second equation in (\ref{jr}) for $s,u,v$ gives
\begin{equation}\label{suv}
cs=[[s,u],v]+[[u,v],s]+[[v,s],u]=h([s,u])[r,v]-a[s,u].
\end{equation}
Applying $h$ to (\ref{suv}), we obtain $0=-2a\,h([s,u])$. Suppose that $a=0$. Then $[r,v]\in K$, and (\ref{suv}) for $s=[r,v]$ reads $c[r,v]=h([[r,v],u])[r,v]$. Since (\ref{suv}) for a nonzero $s\in K$ shows that $[r,v]\neq0$, we have $h([[r,v],u])=c$. On the other hand, applying $h$ to (\ref{ruv}), we obtain $c=-h([[r,v],u])$. Hence, $c=-c$, which contradicts $c\neq0$. Therefore, $a\neq0$ and $h([s,u])=0$ for all $s\in K$, and (\ref{suv}) gives $[s,u]=-a^{-1}cs$.
\end{proof}

\subsection{Ideals} The following proposition is the main step in the proof of Theorem \ref{thm1} and holds over every field of characteristic zero.

\begin{prop}\label{prop3.3}
Every non-Lie $\om$-Lie algebra $L$ of finite dimension $n\geq4$ over $\K$ has an ideal different from $0$ and $L$.
\end{prop}

\begin{proof}
\textsc{Case 1}. Suppose that $T_s=0$ for all $s\in R_0$. Then $[R_0,L]\subseteq R$, and (\ref{lr}) shows that $[R_0,L]\subseteq R_0$. Hence, $R_0$ is an ideal of $L$. Since $1\leq n-3\leq\dim(R_0)\leq n-2$, this ideal is different from $0$ and $L$.

\textsc{Case 2}. Suppose that $T_s\neq0$ for some $s\in R_0$ and that $\la(R)\neq0$. By Lemma \ref{lem3.1}, there exists a subspace of dimension $n-1$ that contains $[L,L]$, and this subspace is an ideal of $L$.

\textsc{Case 3}. Suppose that $T_s\neq0$ for some $s\in R_0$ and that $\la(R)=0$. By Lemma \ref{lem3.2}, we have $[K,u]\subseteq K$, $[K,v]=0$ and $[K,R]=0$. Hence, $K$ is an ideal of $L$ of dimension $n-3\geq1$.
\end{proof}

\subsection{Proof of Theorem \ref{thm1}} Let $L$ be a finite-dimensional simple non-Lie $\om$-Lie algebra over $\C$. Every skew-symmetric bracket on a vector space of dimension at most two is a Lie bracket. Hence, Proposition \ref{prop3.3} shows that $\dim(L)=3$. Since $[L,L]$ is a nonzero ideal of $L$, we have $[L,L]=L$. By \cite{CLZ14}*{Theorem 1.1}, the algebra $L$ is isomorphic to one of the algebras in Table \ref{tab1}. The commutator algebras of $L_1$ and $L_2$ are spanned by $y$ and $z$. Therefore, $L$ is isomorphic to $A_0$, $B$ or $C_{\upalpha}$.

Conversely, let $L$ be one of the algebras $A_0$, $B$ and $C_{\upalpha}$. Table \ref{tab1} shows that $[L,L]=L$. Suppose that $I$ is an ideal of $L$ different from $0$ and $L$. Then the quotient algebra $L/I$ has dimension one or two and satisfies $[L/I,L/I]=L/I$. However, the commutator algebra of an anticommutative algebra of dimension one is zero, and the commutator algebra of an anticommutative algebra of dimension two has dimension at most one. This contradiction shows that $L$ is simple. \qed

\begin{rem}\label{rem3.4}
Theorem \ref{thm1} corrects the list in \cite{CZ17}*{Theorem 1.7}, which contains an algebra $A_{\upalpha}$ for each $\upalpha\in\C$. By \cite{CLZ14}*{Remark 3.5}, all these algebras are isomorphic to $A_0$, and $C_{\upalpha}\cong C_{\upbeta}$ if and only if $\upbeta\in\{\upalpha,\upalpha^{-1}\}$.
\end{rem}

\section{$\om$-Lie Algebras of Dimension 4}\label{sec4}

\noindent In this section, $L$ denotes a non-Lie $\om$-Lie algebra of dimension four over $\C$. By Proposition \ref{prop2.3}, the kernel $R$ of $\om$ has dimension two. We first treat the case $\la(R)=0$, then the case $\la(R)\neq0$, and prove Theorem \ref{thm2} at the end of the section.

\subsection{Algebras with $\la(R)=0$} In this case, $R$ is an abelian subalgebra by Proposition \ref{prop2.3}.

\begin{prop}\label{prop4.1}
If $\la(R)=0$, then $L$ is isomorphic to one of the algebras $E_{1,\upalpha}$, $L_{1,2}$, $L_{1,7}$ and $\A_0$.
\end{prop}

\begin{proof}
\textsc{Case 1}. Suppose that $T_s=0$ for all $s\in R$. Then $R$ is an ideal of $L$. Since $\la$ does not vanish on $[L,L]$ and $\la(R)=0$, the commutator algebra of $L/R$ is a line. We choose $v\in L\setminus R$ such that $\overline{v}$ spans this line, and $u\in L$ such that $[u,v]\in v+R$. Then $\la(v)=\la([u,v])=\om(u,v)\neq0$. After multiplying $v$ by a scalar, we may assume that $\la(v)=\om(u,v)=1$.

Let $D$ and $I_2+N$ be the restrictions of $\ad_u$ and $\ad_v$ to $R$. For $s\in R$, the second equation in (\ref{jr}) gives
$$s=[[u,v],s]+[[v,s],u]+[[s,u],v]=(I_2+N)(s)-D(I_2+N)(s)+(I_2+N)D(s).$$
Hence, $DN-ND=N$. Since $\tr(N^k)=\tr(N^{k-1}(DN-ND))=0$ for all $k\geq1$, the matrix $N$ is nilpotent, and $I_2+N$ is invertible. For $s\in R$, we have $[u+s,v]=[u,v]-(I_2+N)(s)$. Thus, we can replace $u$ by $u+s$ for a suitable $s\in R$ such that $[u,v]=v$, and this replacement does not change $D$ because $R$ is abelian. The algebra $L$ is determined by $D$ and $N$.

\textsc{Subcase 1.1}. Suppose that $N=0$. The replacement of $u$ by $u-av$ with $a\in\C$ does not change $[u,v]=v$ and replaces $D$ by $D-aI_2$. Hence, we may assume that $D$ has the eigenvalue $0$. If $D$ is diagonalizable, then there exist a basis $\{z,e\}$ of $R$ and $\upalpha\in\C$ such that $D(z)=0$ and $D(e)=-\upalpha e$, and the basis $\{u,v,z,e\}$ satisfies the relations of $E_{1,\upalpha}$. If $D$ is not diagonalizable, then $D$ is nilpotent and nonzero, and there exists a basis $\{z,e\}$ of $R$ such that $D(z)=0$ and $D(e)=-z$. Hence, $\{u,v,z,e\}$ satisfies the relations of $L_{1,2}$.

\textsc{Subcase 1.2}. Suppose that $N\neq0$. We choose $e\in R$ with $N(e)\neq0$ and set $z:=-N(e)$. Then $N(z)=0$, and $\{z,e\}$ is a basis of $R$. Since $DN-ND=N$, the kernel $\C z$ of $N$ is stable under $D$. Write $D(z)=az$. Replacing $u$ by $u-av$, we may assume that $D(z)=0$, because $(I_2+N)(z)=z$. This replacement does not change the relations $[u,v]=v$ and $DN-ND=N$. Applying $DN-ND=N$ to $e$, we obtain $N(D(e))=z=-N(e)$. Hence, $D(e)=-e+bz$ for some $b\in\C$. Replacing $e$ by $e-bz$, we have $D(e)=-e$ and $N(e)=-z$. Thus, $[e,u]=e$, $[e,v]=-e+z$, and $\{u,v,z,e\}$ satisfies the relations of $L_{1,7}$.

\textsc{Case 2}. Suppose that $T_s\neq0$ for some $s\in R$. Let $u,v,r,a$ and $K$ be as in Lemma \ref{lem3.2}, and set $c:=\om(u,v)$. Then $K=\C s$ for some $s\in R$, and $[r,v]=-ar+k$ with $k\in K$. We replace $r$ by $r-a^{-1}k$ and $v$ by $[r-a^{-1}k,u]=v+a^{-2}ck$. Since $[K,v]=0$ and $[K,R]=0$, we have $[r,v]=-ar$ for the new vectors, and the other relations in Lemma \ref{lem3.2} remain valid with the same scalars $a$ and $c$. Write $[u,v]=au+bv+t$ with $b\in\C$ and $t\in R$. Then
$$cr=J(r,u,v)=[v,v]+[au+bv+t,r]+[ar,u]=-av+abr+av=abr.$$
Hence, $c=ab$ and $b\neq0$. Replacing $u$, $r$ and $v$ by $b^{-1}u$, $a^{-1}br$ and $a^{-1}v$, we obtain
$$[r,u]=v,\quad [r,v]=-r,\quad [r,s]=0,\quad [s,u]=-s,\quad [s,v]=0,\quad [u,v]=u+v+t$$
for some $t=pr+qs$ with $p,q\in\C$. The replacement of $u$ by $u+\frac{1}{2}pr+qs$ gives $[u,v]=u+v$ and does not change the other relations. Therefore, the basis $\{r,-r-v,-u,s\}$ satisfies the relations of $\A_0$.
\end{proof}

\subsection{Algebras with $\la(R)\neq0$} In this case, we choose $r\in R$ with $\la(r)=1$, and $R_0=\C s$ is one-dimensional. By Proposition \ref{prop2.3}, we have $[r,s]=s$. The vector $r$ is unique up to the addition of a multiple of $s$. We first show that the condition $T_s\neq0$ leads to a single algebra.

\begin{prop}\label{prop4.2}
If $\la(R)\neq0$ and $T_s\neq0$, then $L$ is isomorphic to $L_{2,2}$.
\end{prop}

\begin{proof}
By Lemma \ref{lem3.1}, there exists $w\in L\setminus R$ such that $T_r(\overline{w})=\overline{w}$, $T_s(\overline{w})=0$ and $[L,L]\subseteq P:=R\oplus\C w$. Let $u\in L\setminus P$ and set $v:=[s,u]$. Since $T_s\neq0$, the vector $\overline{v}=T_s(\overline{u})$ is a nonzero multiple of $\overline{w}$. Hence, $P=R\oplus\C v$ and $\om(u,v)\neq0$. Moreover, $\la(v)=0$ by (\ref{lr}). After multiplying $s$ by a scalar, we may assume that $\om(u,v)=1$.

\textsc{Step 1}. Since $[r,u]\in P$ and $\la([r,u])=\la(v)=0$, we have $[r,u]=av+bs$ with $a,b\in\C$. Replacing $r$ by $r-as$ and $u$ by $u-bs$, we may assume that $[r,u]=0$, and the relations $[r,s]=s$ and $[s,u]=v$ remain valid. The first equation in (\ref{jr}) for $r,s,u$ gives $0=[s,u]+[v,r]$. Hence, $[r,v]=v$. Since $T_s(\overline{v})=0$ and $\la([s,v])=0$, we have $[s,v]=cs$ with $c\in\C$. The first equation in (\ref{jr}) for $r,s,v$ gives
$$0=[[r,s],v]+[[s,v],r]+[[v,r],s]=cs-cs+cs=cs.$$
Hence, $[s,v]=0$.

\textsc{Step 2}. Since $[u,v]\in P$ and $\la([u,v])=\om(u,v)=1$, we have $[u,v]=av+r+bs$ with $a,b\in\C$. We replace $u$ by $u-\frac{1}{2}ar$ and $v$ by $[s,u-\frac{1}{2}ar]=v+\frac{1}{2}as$. The relations in Step 1 remain valid, and
$$[u-\tfrac{1}{2}ar,v+\tfrac{1}{2}as]=av+r+bs-\tfrac{1}{2}av-\tfrac{1}{2}av-\tfrac{1}{4}a^2s=r+(b-\tfrac{1}{4}a^2)s.$$
Hence, we may assume that $[u,v]=r+bs$. Finally, we replace $r$ by $r+bs$ and $u$ by $u-bv$. Since $[r+bs,u-bv]=-bv+bv=0$, we have
$$[r,s]=s,\quad [r,u]=0,\quad [r,v]=v,\quad [s,u]=v,\quad [s,v]=0,\quad [u,v]=r.$$
Therefore, the basis $\{u,r,v,s\}$ satisfies the relations of $L_{2,2}$.
\end{proof}

If $T_s=0$, then Case 1 in the proof of Proposition \ref{prop3.3} shows that $\C s$ is an ideal of $L$, and $L$ is an extension of a three-dimensional $\om$-Lie algebra by this ideal.

\begin{prop}\label{prop4.3}
If $\la(R)\neq0$ and $T_s=0$, then $L$ is isomorphic to one of the algebras $L_{1,8}$, $L_{2,1}$, $L_{2,3}$, $\B$ and $\Ca_{\upalpha}$.
\end{prop}

\begin{proof}
Since $\C s$ is an ideal of $L$, there exists a linear function $f$ on $L$ such that $[u,s]=f(u)s$ for all $u\in L$. The second equation in (\ref{jr}) for $s,u,v$ gives
\begin{equation}\label{f}
f([u,v])=\om(u,v)
\end{equation}
for all $u,v\in L$. Moreover, $f(r)=1$ and $f(s)=0$.

Let $Q:=L/\C s$. Since $s\in R$, the form $\om$ induces a bilinear form on $Q$, and $Q$ is an $\om$-Lie algebra with respect to this form. For $u,v\in L$ with $\om(u,v)=1$, we have $J(u,v,r)=r\notin\C s$. Hence, $Q$ is non-Lie. The class of $r$ in $Q$ spans the kernel of the form on $Q$, and the trace of the adjoint map of this class is $\tr(T_r)=1$. By \cite{CLZ14}*{Theorem 1.1}, we may assume that $Q$ is one of the algebras in Table \ref{tab1}. The kernels of the forms on $L_1$ and $A_0$ are spanned by $z$ and $x$, and the maps $\ad_z$ on $L_1$ and $\ad_x$ on $A_0$ are nilpotent. Hence, $Q$ is $L_2$, $B$ or $C_{\upalpha}$. Let $x,y,z\in L$ be representatives of the basis vectors of $Q$. The relations of $Q$ hold in $L$ up to multiples of $s$.

\textsc{Case 1}. Suppose that $Q=B$. By (\ref{f}), we have $f(y)=\om(x,y)=0$, $f(y+z)=\om(x,z)=0$ and $f(x)=\om(y,z)=2$. Hence, $[x,s]=2s$ and $[y,s]=[z,s]=0$. Write $[x,y]=y+as$ with $a\in\C$. Then $[x,y-as]=y-as$, and we replace $y$ by $y-as$. Write $[x,z]=y+z+bs$ with $b\in\C$. Then $[x,z-bs]=y+(z-bs)$, and we replace $z$ by $z-bs$. Write $[y,z]=x+cs$ with $c\in\C$. We replace $x$ by $x+cs$, and this replacement does not change $[x,y]$ and $[x,z]$. Therefore, the basis $\{x,y,z,s\}$ satisfies the relations of $\B$.

\textsc{Case 2}. Suppose that $Q=C_{\upalpha}$. By (\ref{f}), we have $f(y)=\upalpha f(z)=0$ and $f(x)=1+\upalpha$. Since $\upalpha\neq0$, we have $f(z)=0$. Write $[x,y]=y+as$ and $[x,z]=\upalpha z+bs$ with $a,b\in\C$. Since $[x,s]=(1+\upalpha)s$, we have $[x,y-\upalpha^{-1}as]=y-\upalpha^{-1}as$ and $[x,z-bs]=\upalpha(z-bs)$, and we replace $y$ by $y-\upalpha^{-1}as$ and $z$ by $z-bs$. Finally, we replace $x$ by $[y,z]\in x+\C s$, and this replacement does not change $[x,y]$ and $[x,z]$. Therefore, the basis $\{x,y,z,s\}$ satisfies the relations of $\Ca_{\upalpha}$.

\textsc{Case 3}. Suppose that $Q=L_2$. By (\ref{f}), we have $f(y)=\om(x,z)=1$ and $f(z)=\om(y,z)=0$. Replacing $y$ by $[x,z]$, we may assume that $[x,z]=y$. Write $[x,y]=cs$ with $c\in\C$. Since $[s,y]=-s$ and $[s,z]=0$, we have $[x+cs,y]=0$ and $[x+cs,z]=y$, and we replace $x$ by $x+cs$. Write $[y,z]=z+bs$ with $b\in\C$, and set $a:=f(x)$. The $\om$-Jacobi identity gives
$$-y=J(x,y,z)=[[y,z],x]=[z+bs,x]=-y-abs.$$
Hence, $ab=0$. If $a=b=0$, then $\{x,y,z,s\}$ satisfies the relations of $L_{2,1}$. If $a\neq0$, then $b=0$, and $\{-a^{-1}x,y,-az,s\}$ satisfies the relations of $L_{2,3}$. If $b\neq0$, then $a=0$, and we replace $s$ by $bs$. Thus, the nonzero brackets of the basis vectors are
\begin{equation}\label{L18}
[x,z]=y,\qquad [y,z]=z+s,\qquad [y,s]=s,
\end{equation}
and the basis $\{x-z+s,y+z,s,-z\}$ satisfies the relations of $L_{1,8}$.
\end{proof}

\subsection{Proof of Theorem \ref{thm2}} By Propositions \ref{prop4.1}, \ref{prop4.2} and \ref{prop4.3}, every non-Lie $\om$-Lie algebra of dimension four over $\C$ is isomorphic to one of the algebras in Table \ref{tab2}. The algebras in Table \ref{tab2} are non-Lie because their bilinear forms are nonzero. It remains to determine the isomorphisms between these algebras. By (\ref{iso}), an isomorphism preserves $\om$ and $\la$, and maps $R$ onto $R$ and $R_0$ onto $R_0$.

For $E_{1,\upalpha}$, $L_{1,2}$ and $L_{1,7}$, the kernel $R$ is spanned by $z$ and $e$, and for $\A_0$, the kernel $R$ is spanned by $x$ and $e$. In these cases, $\la(R)=0$. For the other algebras in Table \ref{tab2}, we have $\la(R)\neq0$. Hence, the two groups of algebras are treated separately.

\textsc{Case 1}. We consider $E_{1,\upalpha}$, $L_{1,2}$, $L_{1,7}$ and $\A_0$. The kernel $R$ is an ideal in the first three cases, but not in $\A_0$, because $[x,z]=x+y$. Hence, $\A_0$ is not isomorphic to the other three algebras. In the first three cases, a vector $v\in[L,L]+R$ with $\la(v)=1$ is unique modulo $R$, and a vector $u\in L$ with $\om(u,v)=1$ is unique modulo $\C v+R$. Since $R$ is abelian, the restriction of $\ad_v$ to $R$ is an isomorphism invariant up to similarity. For $v=y$, this restriction is the identity map for $E_{1,\upalpha}$ and $L_{1,2}$, but not for $L_{1,7}$. For $E_{1,\upalpha}$ and $L_{1,2}$, the restriction $D$ of $\ad_u$ to $R$ is an invariant up to similarity and up to the addition of scalar matrices. For $u=x$, the difference of the two eigenvalues of $D$ is $\pm\upalpha$ for $E_{1,\upalpha}$ and $0$ for $L_{1,2}$, and $D$ is a scalar matrix for $E_{1,0}$, but not for $L_{1,2}$. Hence, $L_{1,2}$ is not isomorphic to $E_{1,\upalpha}$, and $E_{1,\upalpha}\cong E_{1,\upbeta}$ implies $\upbeta=\pm\upalpha$. Conversely, the basis $\{x+\upalpha y,y,e,z\}$ of $E_{1,\upalpha}$ satisfies the relations of $E_{1,-\upalpha}$.

\textsc{Case 2}. We consider $L_{1,8}$, $L_{2,1}$, $L_{2,2}$, $L_{2,3}$, $\B$ and $\Ca_{\upalpha}$. The line $R_0$ is spanned by $z$ for $L_{1,8}$, and by $e$ for the other algebras. This line is not an ideal of $L_{2,2}$, because $[e,x]=z$, and is an ideal in the other cases. The quotient algebra $L/R_0$ is isomorphic to $L_2$ for $L_{1,8}$, $L_{2,1}$ and $L_{2,3}$, to $B$ for $\B$, and to $C_{\upalpha}$ for $\Ca_{\upalpha}$. By \cite{CLZ14}*{Theorem 1.1}, the algebras $\B$ and $\Ca_{\upalpha}$ are not isomorphic to the other algebras, and $\Ca_{\upalpha}\cong\Ca_{\upbeta}$ implies $\upbeta\in\{\upalpha,\upalpha^{-1}\}$. Conversely, the basis $\{\upalpha^{-1}x,z,-\upalpha^{-1}y,e\}$ of $\Ca_{\upalpha}$ satisfies the relations of $\Ca_{\upalpha^{-1}}$.

For $L_{1,8}$, $L_{2,1}$ and $L_{2,3}$, we compare the function $f$ defined by $[u,s]=f(u)s$ for $s\in R_0$ with the function $\la$. For $L_{1,8}$ and $L_{2,1}$, both functions send $y$ to $1$ and $x,z,e$ to $0$. For $L_{2,3}$, we have $f(x)=-1$ and $\la(x)=-\frac{1}{2}$. Hence, $L_{2,3}$ is not isomorphic to $L_{1,8}$ or $L_{2,1}$. Finally, let $r\in R$ with $\la(r)=1$. For $L_{2,1}$, we have $r=y+ae$ with $a\in\C$, and the eigenspace of $\ad_r$ for the eigenvalue $1$ is spanned by $z$ and $e$. For the algebra with the relations (\ref{L18}), which is isomorphic to $L_{1,8}$, we have $r=y+as$ with $a\in\C$, and the eigenspace of $\ad_r$ for the eigenvalue $1$ is spanned by $s$. Hence, $L_{1,8}$ and $L_{2,1}$ are not isomorphic. This completes the proof of Theorem \ref{thm2}. \qed

\medskip
The subspace spanned by $x,y,z$ is a non-Lie subalgebra for every algebra in Table \ref{tab2}. Therefore, Theorem \ref{thm2} has the following consequence.

\begin{coro}\label{cor4.4}
Every non-Lie $\om$-Lie algebra of dimension four over $\C$ contains a non-Lie subalgebra of dimension three.
\end{coro}

\begin{rem}\label{rem4.5}
Theorem \ref{thm2} corrects \cite{CZ17}*{Corollary 1.6} in two respects. Firstly, the proof in \cite{CZ17} determines all 4-dimensional non-Lie algebras that contain a non-Lie subalgebra of dimension 3, and does not treat the algebras whose 3-dimensional subalgebras are Lie algebras. Corollary \ref{cor4.4} shows that this case does not occur. Thus, the list in \cite{CZ17} contains every isomorphism class. Secondly, that list contains isomorphic algebras, and Table \ref{tab3} describes the isomorphisms.
\end{rem}

\section{Comparison with the Published List}\label{sec5}

\noindent The list in \cite{CZ17}*{Corollary 1.6} consists of the algebras $L_{1,1},\dots,L_{1,8}$, $L_{2,1},\dots,L_{2,4}$, $\B$ and the families $E_{1,\upalpha}$, $F_{1,\upalpha}$, $G_{1,\upalpha}$, $H_{1,\upalpha}$, $\A_{\upalpha}$ and $\Ca_{\upalpha}$. This section describes the isomorphisms between these algebras and the algebras in Table \ref{tab2}. We also discuss a general construction of $\om$-Lie algebras and a commutative analogue of the $\om$-Jacobi identity.

\subsection{Isomorphisms} The algebras in Table \ref{tab3} are given in \cite{CZ17} by the brackets of $e$ with $x,y,z$, together with the relations of $L_1$ for $L_{1,4}$, $L_{1,6}$, $F_{1,\upalpha}$, $G_{1,\upalpha}$ and $H_{1,\upalpha}$, the relations of $L_2$ for $L_{2,4}$, and the relations $[x,y]=x$, $[x,z]=x+y$ and $[y,z]=z+\upalpha x$ for $\A_{\upalpha}$. The remaining algebras in \cite{CZ17} that do not appear in Table \ref{tab2} are $L_{1,1}=E_{1,0}$, $L_{1,5}=E_{1,1}$ and $L_{1,3}=F_{1,0}$. For each $\upalpha\in\C\setminus\{0,4\}$, there exists $\upbeta\in\C\setminus\{0,1,-1\}$ with $\upalpha=(1+\upbeta)^2\upbeta^{-1}$, and we set $c:=\upbeta(\upbeta+1)^{-2}(\upbeta-1)^{-1}$.

\begin{table}[ht]
\caption{Isomorphisms between the algebras in \cite{CZ17} and in Table \ref{tab2}.}\label{tab3}
\renewcommand{\arraystretch}{1.35}
\footnotesize
\begin{tabular}{@{}l|c|c|c|l|l@{}}
\hline
Algebra in \cite{CZ17} & $[e,x]$ & $[e,y]$ & $[e,z]$ & Table \ref{tab2} & New basis\\
\hline
$F_{1,\upalpha}$, $\upalpha\neq1$ & $\upalpha e+y$ & $-e$ & $0$ & $L_{2,3}$ & $\frac{1}{1-\upalpha}(x-e)-y,\ y+e,\ (\upalpha-1)e,\ z$\\
$L_{1,6}$ & $e+y$ & $-e$ & $0$ & $L_{2,1}$ & $x-e,\ y+e,\ -e,\ z$\\
$L_{1,4}$ & $y+z$ & $-e$ & $0$ & $L_{2,3}$ & $x-y-z-e,\ y+e,\ z-e,\ z$\\
$G_{1,0}$ & $e$ & $-e+x$ & $0$ & $\A_0$ & $-e,\ x,\ -y,\ z$\\
$G_{1,4}$ & $e+4y$ & $-e+x$ & $0$ & $\B$ & $2y+\frac{1}{2}e,\ \frac{1}{2}e-x,\ x,\ z$\\
$G_{1,\upalpha}$, $\upalpha\neq0,4$ & $e+\upalpha y$ & $-e+x$ & $0$ & $\Ca_{\upbeta}$ & $(1+\upbeta)y+\frac{\upbeta}{1+\upbeta}e,\ e-(1+\upbeta)x,\ c(\upbeta e-(1+\upbeta)x),\ z$\\
$H_{1,\upalpha}$ & $e+\upalpha y$ & $-e+x+z$ & $0$ & as for $G_{1,\upalpha}$ & $x+z,\ y-z,\ z,\ e+\upalpha z$ (relations of $G_{1,\upalpha}$)\\
$L_{2,4}$ & $e+z$ & $-e$ & $0$ & $L_{2,2}$ & $x+\frac{1}{2}y+\frac{1}{4}z+\frac{1}{8}e,\ y-\frac{1}{4}e,\ z+\frac{1}{2}e,\ e$\\
$\A_{\upalpha}$ & $0$ & $0$ & $e$ & $\A_0$ & $x,\ y,\ z+\frac{1}{2}\upalpha x,\ e$\\
\hline
\end{tabular}
\end{table}

\begin{prop}\label{prop5.1}
In each row of Table \ref{tab3}, the vectors in the last column form a basis that satisfies the relations of the algebra in the fifth column, and in the row of $H_{1,\upalpha}$ a basis that satisfies the relations of $G_{1,\upalpha}$.
\end{prop}

\begin{proof}
The claim follows from a direct computation in each row. We present the computation for $G_{1,\upalpha}$ with $\upalpha\neq0,4$. Let $u:=(1+\upbeta)y+\upbeta(1+\upbeta)^{-1}e$, $v:=e-(1+\upbeta)x$ and $w:=c(\upbeta e-(1+\upbeta)x)$. The relations $[x,y]=y$, $[e,x]=e+\upalpha y$, $[e,y]=-e+x$ and the equation $\upbeta(1+\upbeta)^{-1}\upalpha=1+\upbeta$ give
$$[u,x]=\frac{\upbeta}{1+\upbeta}\,e\quad\textrm{and}\quad [u,e]=(1+\upbeta)(e-x).$$
Hence, $[u,v]=(1+\upbeta)(e-x)-\upbeta e=v$ and $[u,w]=c\upbeta\big((1+\upbeta)(e-x)-e\big)=\upbeta w$. Moreover,
$$[v,w]=c(1+\upbeta)(\upbeta-1)[e,x]=\frac{\upbeta}{1+\upbeta}\,(e+\upalpha y)=u.$$
Since $[x,z]=[e,z]=0$ and $[y,z]=z$, we have $[z,u]=-(1+\upbeta)z$ and $[z,v]=[z,w]=0$. Therefore, the basis $\{u,v,w,z\}$ satisfies the relations of $\Ca_{\upbeta}$.
\end{proof}

Table \ref{tab3} can be used to translate results that were stated case by case for the list in \cite{CZ17}, such as the computation of derivations and automorphisms in \cite{CZZZ18}. For example, the families $G_{1,\upalpha}$ and $H_{1,\upalpha}$ contain the algebras $\A_0$, $\B$ and $\Ca_{\upbeta}$ with $\upbeta\neq1$, whereas $\Ca_1$ is not isomorphic to any member of these two families.

\subsection{Two constructions} An infinite-dimensional $\om$-Lie algebra was given in the last section of \cite{CZ17}. The following example generalizes this algebra and also explains the algebras $\A_0$, $\B$ and $\Ca_{\upalpha}$ in Table \ref{tab2}.

\begin{exam}\label{exam5.2}
Let $Q$ be a non-Lie $\om$-Lie algebra of finite dimension $n\geq3$ over $\K$, let $\la$ be the linear function on $Q$ defined in (\ref{lambda}), and let $V$ be a vector space over $\K$, which can have infinite dimension. We extend the bracket and the form of $Q$ to $L:=Q\oplus V$ by
$$[u,s]=-[s,u]=\la(u)s,\qquad [s,t]=0,\qquad \om(s,u)=\om(u,s)=\om(s,t)=0$$
for all $u\in Q$ and $s,t\in V$. For $u,v\in Q$ and $s\in V$, we have $J(u,v,s)=\la([u,v])s$, and Lemma \ref{lem2.1} gives $J(u,v,s)=\om(u,v)s$. Moreover, $J(u,s,t)=0$ and $J(s,t,w)=0$ for all $s,t,w\in V$. Hence, $L$ is an $\om$-Lie algebra, and every subspace of $V$ is an ideal of $L$. If $\dim(V)=1$ and $Q$ is $A_0$, $B$ or $C_{\upalpha}$, then $L$ is $\A_0$, $\B$ or $\Ca_{\upalpha}$, respectively. If $Q=B$ and $V$ has a countable basis, then $L$ is the algebra in \cite{CZ17}*{Example 8.1}.
\end{exam}

\begin{rem}\label{rem5.3}
In \cite{CZ17}*{Section 8}, we asked for an analogue of $\om$-Lie algebras with a commutative product that contains the Jacobi--Jordan algebras of Burde and Fialowski \cite{BF14}. Let $L$ be a commutative algebra over $\K$ with a product $[-,-]$ that satisfies (\ref{jacobi}) for a symmetric bilinear form $\om$. Setting $u=v=w$ in (\ref{jacobi}), we obtain
\begin{equation}\label{cubic}
[[u,u],u]=\om(u,u)u
\end{equation}
for all $u\in L$. Conversely, the complete linearization of (\ref{cubic}) is (\ref{jacobi}), because $\K$ has characteristic zero. For $\om=0$, these algebras are the Jacobi--Jordan algebras. For $\om\neq0$, a commutative algebra that satisfies (\ref{cubic}) is called a pseudo-composition algebra, and such algebras were studied by Meyberg and Osborn \cite{MO93}. Therefore, the commutative analogue of a non-Lie $\om$-Lie algebra is a pseudo-composition algebra.
\end{rem}

\medskip
\noindent\textbf{Acknowledgements.} We thank the anonymous referees of \cite{CZ17} for their comments. The original version was started during our visits to Queen's University with the support of the China Scholarship Council, and we thank the Department of Mathematics and Statistics of Queen's University for the hospitality, and Yaqing Sun and Yonggang Lu for their help. The original version was partially supported by NNSF of China (11301061, 11401087) and JPSTD (20130522098JH, 20140520052JH).

\setlength{\parindent}{0pt}
\end{document}